\documentclass[12pt,a4paper,reqno]{amsart}
\usepackage[T1]{fontenc}
\usepackage{lmodern}
\usepackage[margin=26mm,heightrounded]{geometry}
\usepackage{amsmath,amssymb,amsthm}
\usepackage{booktabs,array}
\usepackage[expansion=false]{microtype}
\usepackage[hidelinks]{hyperref}

\numberwithin{equation}{section}

\makeatletter
\renewcommand{\@seccntformat}[1]{\csname the#1\endcsname.\enspace}
\renewcommand{\section}{\@startsection{section}{1}{\z@}%
  {.95\linespacing\@plus.3\linespacing}{.5\linespacing}%
  {\normalfont\bfseries\raggedright}}
\renewcommand{\subsection}{\@startsection{subsection}{2}{\z@}%
  {.65\linespacing\@plus.25\linespacing}{.22\linespacing}%
  {\normalfont\itshape\raggedright}}
\makeatother

\newtheorem{theorem}{Theorem}[section]
\newtheorem{lemma}[theorem]{Lemma}
\newtheorem{proposition}[theorem]{Proposition}
\newtheorem{corollary}[theorem]{Corollary}
\newtheorem*{introtheorem}{Theorem~\ref{thm:main}}
\newtheorem*{introcorollary}{Corollary~\ref{cor:problem38}}
\theoremstyle{definition}
\newtheorem{definition}[theorem]{Definition}
\newtheorem{example}[theorem]{Example}
\theoremstyle{remark}
\newtheorem{remark}[theorem]{Remark}
\newif\ifalgpackages
\IfFileExists{algorithm.sty}{\IfFileExists{algpseudocode.sty}{\algpackagestrue}{}}{}
\ifalgpackages
  \usepackage{algorithm}
  \usepackage{algpseudocode}
\fi
\usepackage{caption}
\ifalgpackages\else
  \DeclareCaptionType{algorithm}[Algorithm][List of Algorithms]
  \newcounter{pseudoline}
  \newcount\pseudodepth
  \newcommand{\pseudonumber}[1]{\fontsize{9.5}{11}\selectfont\bfseries
    \ifnum#1<10 0\fi#1:}
  \newenvironment{algorithmic}[1][1]{%
    \setcounter{pseudoline}{0}\pseudodepth=0
    \begin{list}{}{\setlength{\leftmargin}{2.5em}%
      \setlength{\labelwidth}{2em}\setlength{\labelsep}{.5em}%
      \setlength{\itemsep}{0pt}\setlength{\parsep}{0pt}%
      \setlength{\topsep}{1pt}\setlength{\partopsep}{0pt}}%
  }{\end{list}}
  \newcommand{\Require}{\item[]\textbf{Require:}\space}
  \newcommand{\Ensure}{\item[]\textbf{Ensure:}\space}
  \newcommand{\Statex}{\item[]}
  \newcommand{\State}{\stepcounter{pseudoline}%
    \item[\pseudonumber{\arabic{pseudoline}}]\hspace*{\pseudodepth\dimexpr1.5em\relax}\ignorespaces}
  
  \newcommand{\For}[1]{\State\textbf{for} #1 \textbf{do}\advance\pseudodepth by 1\relax}
  \newcommand{\EndFor}{\advance\pseudodepth by -1\relax\State\textbf{end for}}
  \newcommand{\If}[1]{\State\textbf{if} #1 \textbf{then}\advance\pseudodepth by 1\relax}
  \newcommand{\Else}{\advance\pseudodepth by -1\relax\State\textbf{else}\advance\pseudodepth by 1\relax}
  \newcommand{\EndIf}{\advance\pseudodepth by -1\relax\State\textbf{end if}}
  \newcommand{\Return}{\textbf{return}\space}
\fi
\usepackage{needspace}

\ifalgpackages
\algrenewcommand\alglinenumber[1]{%
    \fontsize{9.5}{11}\selectfont\bfseries
    \ifnum#1<10 0\fi#1:
}

\fi

\newenvironment{breakablealgorithm}
{%
    \par\addvspace{\topsep}%
    \noindent\rule{\linewidth}{0.8pt}\par
    \vspace{2pt}%
}
{%
    \par\nobreak\vskip 2pt\nobreak
    \hrule height 0.8pt\relax
    \addvspace{\topsep}%
}

\DeclareMathOperator{\rk}{rank}
\DeclareMathOperator{\nul}{nullity}

\DeclareMathOperator{\diag}{diag}
\newcommand{\F}{\mathcal F}
\newcommand{\FF}{\mathbb F_2}
\newcommand{\one}{\mathbf 1}
\newcommand{\zero}{\mathbf 0}
\newcommand{\doi}[1]{\href{https://doi.org/#1}{\nolinkurl{#1}}}

\makeatletter
\def\@settitle{%
  \begin{center}%
    \baselineskip14\p@\relax
    \bfseries
    \@title
  \end{center}%
}
\def\@setauthors{%
  \begingroup
  \trivlist
  \centering\footnotesize \@topsep30\p@\relax
  \advance\@topsep by -\baselineskip
  \item\relax
  \author@andify\authors
  \def\\{\protect\linebreak}%
  \authors
  \endtrivlist
  \endgroup
}
\makeatother

\title{A Structural Three-Way Classification of Partial-Twuality Polynomials of Binary Delta-Matroids}
\author{Qingying Deng, Zixia Lin\textsuperscript{1}}
\thanks{\textsuperscript{1} Corresponding author.}
\dedicatory{\normalfont
School of Mathematics and Computational Science, Xiangtan University, PR China\\
Email: \texttt{qingying@xtu.edu.cn};\texttt{13025580327@163.com}
}

\newcommand{\StructuralClassification}{%
Let \(D\) be a connected binary delta-matroid on \(E\), and let
\(\bullet\in\{\ast\times,\times\ast\}\).
\begin{enumerate}
\item If \(D\) is even, then \({}^{\partial}w_D^\bullet\) is even
if and only if \(D^\bullet\) is even.
\item If \(D\) is non-even, then \({}^{\partial}w_D^\bullet\) is even
if and only if \(D^\bullet=D\) as labelled delta-matroids.
\end{enumerate}
In either case, if the polynomial is not even, it is both even-interpolating and odd-interpolating.%
}
\newcommand{\MatrixClassification}{%
Let \(C\) be a symmetric binary matrix and let \(C_1,\ldots,C_s\) be the
principal blocks of \(C\) corresponding to the connected components of \(H(C)\).
\begin{enumerate}
\item \(P_{\langle\ast\times\rangle}(C,z)\) is even if and only if
\(C_i\one=\zero\) for every alternating block \(C_i\) and
\(C_i^2+C_i+I=0\) for every non-alternating block \(C_i\).
\item \(P_{\langle\times\ast\rangle}(C,z)\) is even if and only if \(C^2+C+I=0\).
\end{enumerate}
In either case, if the polynomial is not even, it is both even-interpolating
and odd-interpolating.%
}

\begin{document}
\pagestyle{plain}

\begin{abstract}
\emergencystretch=3em Gross, Mansour, and Tucker introduced partial-twuality polynomials of ribbon graphs and investigated their interpolation properties. Yan and Jin extended these polynomials to set systems, yielding partial-\(\bullet\) polynomials with \mbox{\(\bullet\in\{\ast,\times,\ast\times,\times\ast,\ast\times\ast\}\)}, where \(\ast\) and \(\times\) denote twist and loop complementation, respectively. Li, Yan, and Jin proved that for every binary delta-matroid, each of these five polynomials is either even, odd, or both even-interpolating and odd-interpolating. Deng and Lin gave a necessary and sufficient condition for determining which of the three cases occurs for \(\bullet=\ast\). The characterizations for \(\bullet\in\{\times,\ast\times\ast\}\) follow from the results of Yan and Jin. In this paper, we give a structural classification for the remaining two cases \(\bullet\in\{\ast\times,\times\ast\}\). Consequently, we answer a problem posed by Deng, Jin, and Yan for symmetric binary matrices. Finally, we apply our results to ribbon graphs.
\end{abstract}

\maketitle

\section{Introduction}

Chmutov~\cite{Chmutov2009} introduced partial duality for ribbon graphs.
Ellis-Monaghan and Moffatt~\cite{EM2012} studied the ribbon group action
generated by partial duality and partial Petriality. Gross, Mansour, and
Tucker~\cite{GMT2020} introduced the partial-dual polynomial of a ribbon
graph, which enumerates its partial duals by Euler genus. They subsequently
extended this polynomial to the other four nonidentity
partial-twualities~\cite{GMT2021}.

Gross, Mansour, and Tucker~\cite{GMT2020} proved that the partial-dual
Euler-genus polynomial of an orientable ribbon graph is even-interpolating.
For non-orientable ribbon graphs, they asked for sufficient conditions
under which this polynomial is even-interpolating, odd-interpolating,
or both. Using Bouchet's framework of delta-matroids~\cite{Bouchet1987},
Zhao and Yan~\cite{ZY} proved that the
twist polynomial of any binary delta-matroid is either even, odd, or
both even-interpolating and odd-interpolating. This trichotomy applies
in particular to the partial-dual Euler-genus polynomials of ribbon
graphs~\cite{YJTwist}.
Deng and Lin~\cite{DL} gave a necessary and sufficient condition for
determining which of the three cases occurs for the twist polynomial
of a binary delta-matroid.
Li, Yan, and Jin~\cite{LYJ} extended the trichotomy of Zhao and Yan
to the other four partial-twuality polynomials introduced by Yan and
Jin~\cite{YJ}. The corresponding problem is to characterize, for each
\(\bullet\in\{\times,\ast\times\ast,\ast\times,\times\ast\}\),
the binary delta-matroids \(D\) for which
\({}^{\partial}w_D^\bullet(z)\) is even, odd, or both even-interpolating
and odd-interpolating. Here \(\ast\) denotes twist and
\(\times\) denotes loop complementation.
For loop complementation and its dual, the criteria follow from the
results of Yan and Jin~\cite{YJ}. It remains to consider the two
operations of order three, \(\ast\times\) and \(\times\ast\).

A related interpolation problem arises for matrices.
For a bouquet, that is, a ribbon graph with one vertex, Yan and
Jin~\cite{YJSigned} showed that its signed intersection graph determines
its partial-dual polynomial. They subsequently extended this result to
all five partial-twuality polynomials~\cite{YJ}. Deng, Jin, and
Yan~\cite{DJY} expressed the Euler genera of the partial-twuals of a
bouquet in terms of ranks and nullities of matrices derived from the
binary adjacency matrix of its signed intersection graph. These formulas
led them to define five partial-twuality polynomials for square matrices
over an arbitrary field and to pose the following interpolation problem.

We use
\(\ast,\times,\ast\times,\times\ast,\ast\times\ast\) as indices for the
matrix polynomials denoted in~\cite{DJY} by
\(P_{\langle\delta\rangle}, P_{\langle\tau\rangle},
P_{\langle\tau\delta\rangle}, P_{\langle\delta\tau\rangle}\)
and \(P_{\langle\tau\delta\tau\rangle}\), respectively.

\medskip
\noindent
\textbf{Problem 1~\cite[Problem~38]{DJY}.}
\textit{For a square matrix \(M\) over a field and
\(\bullet\in\{\ast,\times,\allowbreak\ast\times,\allowbreak\times\ast,\ast\times\ast\}\),
determine conditions under which
\(P_{\langle\bullet\rangle}(M,z)\) is even-interpolating,
odd-interpolating, or both.}

The link between the two classification problems comes from the
representation of binary delta-matroids by symmetric binary matrices.
For a symmetric binary matrix \(C\), the index sets of its nonsingular
principal submatrices form the feasible sets of a binary delta-matroid
\(D(C)\)~\cite{BouchetRep1987}. As we show in
Proposition~\ref{prop:matrix-width}, for each of the five operations,
\[
 P_{\langle\bullet\rangle}(C,z)={}^{\partial}w_{D(C)}^\bullet(z).
\]
Thus a classification for binary delta-matroids yields one for symmetric
binary matrices. In this paper, we characterize the binary delta-matroids
for which each of the three cases occurs for \(\ast\times\) and
\(\times\ast\), thereby completing the solution of Problem~1 for
symmetric binary matrices. Our main result is the following.

\begin{introtheorem}
\StructuralClassification
\end{introtheorem}

Here equality as labelled delta-matroids means that two
delta-matroids on the same ground set are equal without
permuting the elements.

The product formula for direct sums extends this classification to
arbitrary binary delta-matroids. In particular, neither of the two
polynomials can be odd.

The key to the proof is a relation between width and distance. Let
\(d_D(A)\) be the minimum of \(|A\triangle F|\) over all feasible sets
\(F\) of \(D\). By Lemma~\ref{lem:width}, for every \(A\subseteq E\),
\[
 w(D^{\ast\times\mid A})=|E|-d_D(A)-d_{D^{\ast\times}}(A).
\]
Thus all exponents have the same parity precisely when the two distance
functions differ by a constant modulo two. For even \(D\), the parity
of \(d_D(A)\) is determined by \(|A|\) and the common parity of the
feasible set sizes. For connected non-even \(D\), our uniqueness
theorem (Theorem~\ref{thm:rigidity}) shows that if \(d_N-d_D\) is constant
modulo two for a binary delta-matroid \(N\) on the same labelled ground
set, then \(N=D\). Taking \(N=D^{\ast\times}\) gives the labelled equality
in the second part of Theorem~\ref{thm:main}.
The case of \(\times\ast\) follows by duality.

\Needspace{12\baselineskip}
Specializing Theorem~\ref{thm:main} and its componentwise extension
to \(D(C)\) gives the following matrix criteria.

\begin{introcorollary}
\MatrixClassification
\end{introcorollary}

Here \(H(C)\) is the graph on the index set of \(C\) in which distinct
vertices \(i\) and \(j\) are adjacent exactly when \(C_{ij}=1\).
A block is alternating if its diagonal is zero, and \(\one\) denotes
the all-ones vector of the appropriate dimension.

Together with the characterizations for the other three operations
and the interpolation result of Deng, Jin, and Yan~\cite[Theorem~27]{DJY},
these criteria answer Problem~1 for symmetric binary matrices.

The paper is organized as follows. Section~\ref{sec:prelim} contains the
preliminaries. In Section~\ref{sec:rigidity}, we prove a uniqueness theorem
for binary delta-matroids. In Section~\ref{sec:main}, we prove
Theorem~\ref{thm:main} and extend it to arbitrary binary delta-matroids.
Section~\ref{sec:cases} gives matrix criteria and a classification algorithm
and proves Corollary~\ref{cor:problem38}. Finally, in
Section~\ref{sec:ribbon}, we apply our results to ribbon graphs.

\section{Preliminaries}\label{sec:prelim}

\subsection{Set systems and delta-matroids}\label{subsec:systems}

A \emph{set system} \(D=(E,\F)\) consists of a finite ground set \(E\)
and a family \(\F\subseteq 2^E\). We call the members of \(\F\)
\emph{feasible sets} and write \(\F(D)=\F\). The system is \emph{proper}
if \(\F\ne\varnothing\). For \(X,Y\subseteq E\), put
\(X\triangle Y=(X\cup Y)\setminus(X\cap Y)\).
We often omit braces around singletons, writing, for example,
\(X\triangle e\) for \(X\triangle\{e\}\).

\begin{definition}[{\cite{Bouchet1987}}]\label{def:delta}
A \emph{delta-matroid} is a proper set system \(D=(E,\F)\) satisfying
the symmetric exchange axiom. For all \(X,Y\in\F\) and \(u\in X\triangle Y\),
there is a \(v\in X\triangle Y\), possibly \(v=u\), such that
\(X\triangle\{u,v\}\in\F\).
\end{definition}

For a proper set system \(D\), let \(\F_{\max}(D)\) and \(\F_{\min}(D)\)
denote the families of feasible sets of maximum and minimum cardinality,
respectively. Write
\[
 r_{\max}(D)=\max_{F\in\F}|F|,\qquad
 r_{\min}(D)=\min_{F\in\F}|F|.
\]
The \emph{width} of \(D\) is \(w(D)=r_{\max}(D)-r_{\min}(D)\).
We call \(D\) \emph{normal}
if \(\varnothing\in\F\), and \emph{even} if all feasible sets have
cardinalities of the same parity. Equivalently, \(D\) is even if and
only if \(|X\triangle Y|\) is even for all \(X,Y\in\F\). The common
parity of the cardinalities may be odd.

\subsection{Twist, loop complementation, and partial-twuality polynomials}\label{subsec:twualities}

Let \(D=(E,\F)\) be any set system. Its \emph{twist}~\cite{Bouchet1987} by \(A\subseteq E\)
is \(D^{\ast\mid A}=(E,\F\triangle A)\), where
\[
 \F\triangle A=\{X\triangle A:X\in\F\}.
\]
The \emph{dual} of \(D\) is \(D^\ast=D^{\ast\mid E}\).
The \emph{loop complementation}~\cite{BHGroup} of \(D\) at \(e\in E\) is the set
system \(D^{\times\mid e}\) on \(E\) with the family of feasible sets
\[
 \F(D^{\times\mid e})=
 \F\triangle\{F\cup e:F\in\F,\ e\notin F\}.
\]
Here the symmetric difference is taken between two families of sets.

Operations on distinct elements commute. For a fixed element \(e\in E\),
twist and loop complementation generate a group isomorphic to
\(S_3\)~\cite{BHGroup}, with
\(\ast^2=\times^2=(\ast\times)^3=1\).
For \(A\subseteq E\) and
\(\bullet\in\{\ast,\times,\ast\times,\times\ast,\ast\times\ast\}\),
let \(D^{\bullet\mid A}\) denote the set system obtained by applying
\(\bullet\) to each element of \(A\). We read the operations from
left to right. For example,
\(D^{\ast\times\mid A}=(D^{\ast\mid A})^{\times\mid A}\).
We write \(D^\bullet=D^{\bullet\mid E}\).

\begin{lemma}\label{lem:composite-families}
For every set system \(D=(E,\F)\) and \(e\in E\),
\[
\begin{aligned}
 \F(D^{\ast\times\mid e})
   &=\{F\triangle\{e\}:F\in\F\}\triangle\{F\in\F:e\in F\},\\[6pt]
 \F(D^{\times\ast\mid e})
   &=\{F\triangle\{e\}:F\in\F\}\triangle\{F\in\F:e\notin F\},\\[6pt]
 \F(D^{\ast\times\ast\mid e})
   &=\F\triangle\{F\setminus\{e\}:F\in\F,\ e\in F\}.
\end{aligned}
\]
\end{lemma}
\begin{proof}
The first two identities follow directly from the definitions of twist and loop complementation. For the third, see Brijder and Hoogeboom~\cite{BHGroup}.
\end{proof}

Since each operation is invertible and fixes the empty family, the width of \(D^{\bullet\mid A}\) is well defined whenever \(D\) is proper.

\begin{definition}[{\cite{YJ}}]\label{def:partial-polynomial}
For a proper set system \(D=(E,\F)\) and any of the five
nonidentity operations \(\bullet\),
the \emph{partial-\(\bullet\) polynomial} of \(D\) is
\[
 {}^{\partial}w_D^\bullet(z)
 =\sum_{A\subseteq E}z^{w(D^{\bullet\mid A})}.
\]
\end{definition}

\subsection{Binary delta-matroids and connected components}\label{subsec:binary}

Let \(C\) be a symmetric matrix over \(\FF=\mathrm{GF}(2)\) with
rows and columns indexed by \(E\). For \(A\subseteq E\), write \(C[A]\)
for the principal submatrix indexed by \(A\). Set \(D(C)=(E,\F(C))\),
where
\[
 \F(C)=\{A\subseteq E:C[A]\text{ is nonsingular over }\FF\}.
\]
By convention, \(C[\varnothing]\) is nonsingular. Thus \(D(C)\) is
a normal delta-matroid~\cite{BouchetRep1987}.

\begin{definition}[{\cite{BD}}]\label{def:binary}
A delta-matroid is \emph{binary} if one of its twists is isomorphic
to \(D(C)\) for some symmetric binary matrix \(C\).
\end{definition}

Consequently, every binary delta-matroid admits a representation
\(D=D(C)^{\ast\mid S}\), where \(C\) is a symmetric binary matrix indexed
by \(E\) and \(S\subseteq E\).

A delta-matroid is \emph{vf-safe} if every sequence of twists and loop
complementations yields a delta-matroid. Since binary delta-matroids
are closed under these operations, every binary delta-matroid is
vf-safe~\cite{BH}.

We write \(\one\) and \(\zero\) for the all-ones and zero vectors
of the required dimension.

A symmetric binary matrix \(C\) is \emph{alternating} if
\(\diag C=\zero\), where \(\diag C\) denotes the vector of diagonal
entries of \(C\).
Then \(D(C)\) is even if and only if \(C\) is alternating. Indeed, every nonsingular principal submatrix of an
alternating matrix has even order. Conversely, if \(C_{ii}=1\), then
both \(\varnothing\) and \(\{i\}\) are feasible, so \(D(C)\) is non-even.
Twisting preserves evenness because it preserves the symmetric
difference of any two feasible sets.

Let \(D_1=(E_1,\F_1)\) and \(D_2=(E_2,\F_2)\) be delta-matroids
on disjoint ground sets. Their \emph{direct sum} is
\[
 D_1\oplus D_2
 =
 \bigl(E_1\cup E_2,\{F_1\cup F_2:F_1\in\F_1,\ F_2\in\F_2\}\bigr).
\]
A delta-matroid on a nonempty ground set is \emph{connected} if it
cannot be expressed as a direct sum of two delta-matroids on nonempty
ground sets.

Let \(H(C)\) be the graph on \(E\) in which distinct vertices \(i\)
and \(j\) are adjacent if and only if \(C_{ij}=1\).

\begin{lemma}\label{lem:components}
Let \(D=D(C)^{\ast\mid S}\) be a binary delta-matroid. If
\(E_1,\ldots,E_s\) are the vertex sets of the connected components
of \(H(C)\), then the connected components of \(D\) are
\[
 D_i=D(C[E_i])^{\ast\mid(S\cap E_i)},\qquad i=1,\ldots,s.
\]
\end{lemma}
\begin{proof}
The connected components of \(D(C)\) are precisely the delta-matroids
\(D(C[E_i])\)~\cite{YJTwist}. Since twisting acts separately on the
summands of a direct sum~\cite{YJ} and is involutive, the result follows.
\end{proof}

\begin{proposition}[{\cite{YJ}}]\label{prop:product}
Let \(D=D_1\oplus\cdots\oplus D_s\) be a direct sum of binary delta-matroids.
For any of the five nonidentity operations \(\bullet\),
\begin{equation}\label{eq:product}
 {}^{\partial}w_D^\bullet(z)=\prod_{i=1}^{s}{}^{\partial}w_{D_i}^\bullet(z).
\end{equation}
\end{proposition}

The empty product is understood to be \(1\). For \(\ast\times\) and
\(\times\ast\), it suffices by~\eqref{eq:product} to consider
connected binary delta-matroids.

\subsection{Parity interpolation of partial-twuality polynomials}\label{subsec:interpolation}

Let \(p(z)=\sum_{j\geq 0}a_jz^j\) be a nonzero polynomial with
nonnegative coefficients. Its support is
\[
 \operatorname{supp}(p)=\{j\geq 0:a_j>0\}.
\]
We call \(p\) \emph{interpolating} if \(\operatorname{supp}(p)\) is
an interval of integers.

For \(\epsilon\in\{0,1\}\), put
\[
 S_\epsilon(p)=\{j\in\operatorname{supp}(p):j\equiv\epsilon\pmod 2\}.
\]
We call \(S_0(p)\) and \(S_1(p)\) the even and odd supports of \(p\),
respectively. We say that \(S_\epsilon(p)\) is \emph{interpolating}
if it is nonempty and contains every integer of parity \(\epsilon\)
between its minimum and maximum.
Following~\cite{LYJ,ZY}, we call \(p\) \emph{even-interpolating}
if \(S_0(p)\) is interpolating and \emph{odd-interpolating}
if \(S_1(p)\) is interpolating.

The polynomial \(p\) is \emph{even} if \(S_1(p)=\varnothing\) and
\emph{odd} if \(S_0(p)=\varnothing\). In either case, we say that
\(p\) has \emph{a single parity}.

\begin{theorem}[{\cite{LYJ}}]\label{thm:known}
Let \(D\) be a binary delta-matroid. For any of the five nonidentity
operations \(\bullet\), the polynomial \({}^{\partial}w_D^\bullet\)
is even, odd, or both even-interpolating and odd-interpolating.
\end{theorem}

\subsection{Distance functions and matrix representations}\label{subsec:paired}

The \emph{distance function} of a proper set system \(D=(E,\F)\) is defined by
\[
 d_D(A)=\min_{F\in\F}|A\triangle F|,
 \qquad A\subseteq E.
\]
For any \(A,S\subseteq E\), the definition gives \(d_{D^{\ast\mid S}}(A)=d_D(A\triangle S)\).
For a symmetric binary matrix \(C\) indexed by \(E\), Brijder and
Hoogeboom~\cite{BH} proved that
\begin{equation}\label{eq:nullity}
 d_{D(C)}(A)=\nul C[A]\qquad(A\subseteq E).
\end{equation}

Let \(U\) and \(V\) be \(n\times n\) binary matrices with columns
\(u_e\) and \(v_e\), respectively, indexed by \(e\in E\), where \(n=|E|\).
Suppose that \([U\mid V]\) has row rank \(n\) and satisfies
\begin{equation}\label{eq:uv-identity}
 UV^{\mathsf T}+VU^{\mathsf T}=0.
\end{equation}
Equivalently, its row space has dimension \(n\), and any two vectors
\((x,y)\) and \((x',y')\) in it satisfy \(x\cdot y'+x'\cdot y=0\).
For \(A\subseteq E\), let \(T_A\) be the matrix whose column indexed
by \(e\) is \(v_e\) if \(e\in A\) and \(u_e\) otherwise.
We say that \([U\mid V]\) \emph{represents} \(D=(E,\F)\) if
\[
 \F=\{A\subseteq E:T_A\text{ is nonsingular}\}.
\]

\begin{lemma}\label{lem:distance-rank}
Let \(D=D(C)^{\ast\mid S}\) be a binary delta-matroid on \(E\).
The matrix \([U\mid V]\) obtained from \([I_n\mid C]\) by swapping
the column pairs indexed by \(S\) represents \(D\), and
\begin{equation}\label{eq:transversal}
 d_D(A)=\nul T_A\qquad(A\subseteq E).
\end{equation}
Moreover,
\begin{equation}\label{eq:ranks}
 r_{\min}(D)=n-\rk U,\qquad
 r_{\max}(D)=\rk V,\qquad
 w(D)=\rk U+\rk V-n.
\end{equation}
\end{lemma}
\begin{proof}
Since \(C\) is symmetric, \([I_n\mid C]\) satisfies
\eqref{eq:uv-identity}. Swapping the two columns in any pair
preserves both the row rank and the contribution
\(u_ev_e^{\mathsf T}+v_eu_e^{\mathsf T}\) to the left-hand
side of~\eqref{eq:uv-identity}. Hence \([U\mid V]\) also
satisfies~\eqref{eq:uv-identity} and has row rank \(n\).

Put \(B=A\triangle S\). By construction, the columns of
\(T_A\) indexed by \(B\) come from \(C\), while the remaining
columns come from \(I_n\). After simultaneously reordering
the rows and columns so that the elements of \(E\setminus B\)
precede those of \(B\), the matrix \(T_A\) takes the form
\[
 \begin{pmatrix}
 I_{n-|B|}&C[E\setminus B,B]\\
 0&C[B]
 \end{pmatrix}.
\]
Consequently,
\[
 \nul T_A=\nul C[B]=d_{D(C)}(B)=d_D(A),
\]
where the second equality follows from~\eqref{eq:nullity}
and the last from \(D=D(C)^{\ast\mid S}\) and \(B=A\triangle S\).
Thus \(T_A\) is nonsingular if and only if \(A\in\F(D)\),
so \([U\mid V]\) represents \(D\).

Taking \(A=\varnothing\) and \(A=E\), respectively, gives
\[
 r_{\min}(D)=d_D(\varnothing)=\nul U,\qquad
 n-r_{\max}(D)=d_D(E)=\nul V.
\]
Equation~\eqref{eq:ranks} now follows from the
rank--nullity theorem.
\end{proof}

Yu, Hao, and Liu~\cite{YHL} introduced the following operations on
paired matrices, with the blocks ordered as \([V\mid U]\).
In our notation, twist and loop complementation act on each pair
of columns of \([U\mid V]\) as follows.
\begin{equation}\label{eq:actions}
 \ast:(u,v)\longmapsto(v,u),\qquad
 \times:(u,v)\longmapsto(u,u+v).
\end{equation}
Both operations are invertible and preserve~\eqref{eq:uv-identity},
since the contribution of the pair is unchanged over \(\FF\).
Swapping \(u_e\) and \(v_e\) replaces \(T_A\) by
\(T_{A\triangle\{e\}}\), which gives the twist at \(e\).
Replacing \(v_e\) by \(u_e+v_e\) leaves \(T_A\) unchanged if \(e\notin A\).
If \(e\in A\), the resulting matrix \(T'_A\) satisfies
\[
 \det T'_A=\det T_A+\det T_{A\setminus\{e\}}.
\]
Thus the feasibility of \(A\) changes exactly when \(e\in A\) and
\(A\setminus\{e\}\) is feasible in \(D\), as required for loop
complementation.

The following lemma gives a matrix formulation of the
uniqueness of the Lagrangian subspace corresponding to
a binary delta-matroid under Zhukov's
bijection~\cite{Zhukov}.

\begin{lemma}\label{lem:row-space}
Any two matrices representing the same binary delta-matroid
on a fixed labelled ground set have the same row space.
\end{lemma}
\begin{proof}
Let \([U\mid V]\) and \([U'\mid V']\) represent the same binary
delta-matroid \(D\) on the labelled ground set \(E\).
Fix \(A\in\F(D)\). By~\eqref{eq:actions}, swapping the two columns
in each pair of \([U\mid V]\) indexed by \(A\) gives a representation of
\(D^{\ast\mid A}\) with first block \(T_A\).
Since \(T_A\) is nonsingular, left multiplication by \(T_A^{-1}\)
gives a representation \([I_n\mid K]\) of the same delta-matroid.
By~\eqref{eq:uv-identity}, \(K\) is symmetric.
Hence Lemma~\ref{lem:distance-rank} with \(S=\varnothing\) gives
\(D^{\ast\mid A}=D(K)\).

The feasible sets of \(D(K)\) of size one or two determine \(K\)
uniquely~\cite{YJTwist}. More precisely,
\begin{equation}\label{eq:recovery}
\begin{aligned}
 K_{ii}&=\mathbf{1}_{\{\{i\}\in\F(D(K))\}},\\
 K_{ij}&=\mathbf{1}_{\{\{i,j\}\in\F(D(K))\}}+K_{ii}K_{jj}
 \qquad(i\ne j),
\end{aligned}
\end{equation}
where \(\mathbf{1}_{\{P\}}\) is \(1\) if \(P\) holds and \(0\) otherwise.

Applying the same steps to \([U'\mid V']\) with the same \(A\)
therefore gives the same matrix \([I_n\mid K]\).
Since invertible row operations preserve the row space, reversing
the column swaps proves the assertion.
\end{proof}

\Needspace{16\baselineskip}
For \(A\subseteq E\), let \(I_A\) denote the diagonal matrix whose
diagonal entries are \(1\) precisely on \(A\), and write
\(A^c=E\setminus A\), as in~\cite{DJY}.

For \(\bullet\in\{\ast,\times,\ast\times,\times\ast,\ast\times\ast\}\),
we use the matrix partial-twuality polynomial
\[
 P_{\langle\bullet\rangle}(C,z)
 =\sum_{A\subseteq E}z^{r_{\langle\bullet\rangle}(C,A)},
\]
where the exponent functions \(r_{\langle\bullet\rangle}(C,A)\)
are given in the table below.

\begin{proposition}\label{prop:matrix-width}
Let \(C\) be a symmetric binary matrix indexed by \(E\).
For every \(A\subseteq E\) and each \(\bullet\) in the table below,
\[
 r_{\langle\bullet\rangle}(C,A)=w(D(C)^{\bullet\mid A}).
\]
\[
\begin{array}{cl}
\toprule
\bullet & r_{\langle\bullet\rangle}(C,A)\\
\midrule
\ast & \rk C[A]+\rk C[A^c]\\
\times & \rk(C+I_A)\\
\ast\times & \rk(C+I_A)-\nul C[A]\\
\times\ast & \rk\bigl((C+I_A)[A]\bigr)+\rk C[A^c]\\
\ast\times\ast & \rk C-\nul\bigl((C+I_A)[A]\bigr)\\
\bottomrule
\end{array}
\]
Consequently \(P_{\langle\bullet\rangle}(C,z)={}^{\partial}w_{D(C)}^\bullet(z)\).
\end{proposition}

\begin{proof}
Apply \(\bullet\) to the column pairs of \([I\mid C]\) indexed by
\(A\), reading products from left to right. By~\eqref{eq:actions},
the resulting matrix \([U\mid V]\) represents \(D(C)^{\bullet\mid A}\).
By Lemma~\ref{lem:row-space}, the block ranks are independent
of the representation. Hence, by Lemma~\ref{lem:distance-rank},
\[
 w(D(C)^{\bullet\mid A})=\rk U+\rk V-|E|.
\]
For \(\bullet=\ast\times,\times\ast,\ast\times\ast\), the pair \((u,v)\)
becomes \((v,u+v)\), \((u+v,u)\) and \((u+v,v)\), respectively.
For all five operations, eliminating the columns of the identity
retained in or transferred to each block gives
the corresponding rank formula in the table, using
\(\rk B[A]=|A|-\nul B[A]\) for \(B=C\) or \(C+I_A\).
Summing over \(A\subseteq E\) completes the proof.
\end{proof}

\section{Uniqueness theorem for binary delta-matroids}\label{sec:rigidity}

We establish a uniqueness theorem for connected non-even binary
delta-matroids in terms of distance parity.

\begin{lemma}\label{lem:even}
A proper set system \(N=(E,\F)\) is even if and only if there exists
\(q\in\FF\) such that
\[
 d_N(A)\equiv |A|+q\pmod2
 \qquad\text{for every }A\subseteq E.
\]
\end{lemma}
\begin{proof}
Suppose that \(|F|\equiv q\pmod2\) for every \(F\in\F\).
For any \(A\subseteq E\) and \(F\in\F\), \(|A\triangle F|\equiv |A|+|F|\equiv |A|+q\pmod2\).
The desired congruence follows from the definition of \(d_N(A)\).
Conversely, taking \(A=F\) for any \(F\in\F\) gives \(0=d_N(F)\equiv |F|+q\pmod2\).
Hence \(N\) is even.
\end{proof}

\begin{lemma}[{\cite{BH}}]\label{lem:min}
Let \(N=(E,\F)\) be a delta-matroid and let \(e\in E\). If \(r_{\min}(N^{\ast\mid e})=r_{\min}(N)\),
then \(\F_{\min}(N^{\ast\mid e})=\F_{\min}(N)\),
and no member of this common family contains \(e\).
\end{lemma}

Let \(C\) be a symmetric binary matrix indexed by \(E\), and let
\(t\in E\) satisfy \(C_{tt}=1\). With \(t\) first in the row and
column order, the principal pivot transform of \(C\) at \(t\) is
\begin{equation}\label{eq:pivot}
 C\ast t
 =
 \begin{pmatrix}
 1&b^{\mathsf T}\\
 b&H+bb^{\mathsf T}
 \end{pmatrix}
 \quad\text{when}\quad
 C=
 \begin{pmatrix}
 1&b^{\mathsf T}\\
 b&H
 \end{pmatrix}.
\end{equation}
Since \(D(C\ast t)=D(C)^{\ast\mid t}\)~\cite[Section~7]{BH},
the distance formula for twists and~\eqref{eq:nullity} give
\begin{equation}\label{eq:pivot-nullity}
 \nul((C\ast t)[A])=\nul C[A\triangle\{t\}]
 \qquad(A\subseteq E).
\end{equation}

\begin{lemma}[{\cite{DL}}]\label{lem:propagation}
Let \(C\) be a symmetric binary matrix indexed by \(E\).
Suppose that \(H(C)\) is connected and \(\diag C\ne\zero\).
For each \(j\in E\), there exists a sequence of principal pivot
transforms of the form~\eqref{eq:pivot} such that the resulting
matrix has \(j\)-th diagonal entry one.
\end{lemma}

\begin{lemma}\label{lem:matrix}
Let \(C\) and \(K\) be symmetric binary matrices indexed by the same
nonempty set \(E\). Suppose that \(H(C)\) is connected and
\(\diag C\ne\zero\). If
\[
 \rk C[A]\equiv\rk K[A]\pmod2
 \qquad\text{for every }A\subseteq E,
\]
then \(C=K\).
\end{lemma}
\begin{proof}
We adapt the pivot argument of~\cite[Theorem~3.3]{DL}. Taking \(A=\{i\}\) gives \(C_{ii}=K_{ii}\) for every \(i\).

Suppose that \(C_{tt}=K_{tt}=1\). For \(j\ne t\), the principal submatrix on \(\{t,j\}\) has the form
\[
 \begin{pmatrix}1&a\\a&d\end{pmatrix}.
\]
Its rank is two if \(a+d=1\), and one if \(a+d=0\). Equivalently, its rank parity is \(1+a+d\pmod2\).
Since \(C_{jj}=K_{jj}\) and the rank parities on \(\{t,j\}\) agree, we obtain \(C_{tj}=K_{tj}\). Thus the entire \(t\)-th rows of \(C\) and \(K\) agree.

Perform the singleton principal pivot at \(t\) in both matrices, and denote the results by \(C'\) and \(K'\). The pivot is valid in both because their \(t\)-th diagonal entries are one. The common pivot row means that the vector \(b\) in~\eqref{eq:pivot} is the same for the two matrices. Hence \(C'+K'=C+K\).

The rank congruence is also preserved. From the original hypothesis and the equality of the sizes of corresponding principal submatrices, we have
\[
 \nul C[B]\equiv\nul K[B]\pmod2
 \qquad(B\subseteq E).
\]
Using~\eqref{eq:pivot-nullity}, for every \(A\subseteq E\) this gives
\[
 \nul C'[A]
 =\nul C[A\triangle\{t\}]
 \equiv
 \nul K[A\triangle\{t\}]
 =\nul K'[A]\pmod2.
\]
Since \(C'[A]\) and \(K'[A]\) have the same order \(|A|\), their ranks also have the same parity. Thus the hypothesis persists after the simultaneous pivot.

Fix \(j\in E\). By Lemma~\ref{lem:propagation}, we can apply a sequence
of principal pivot transforms to \(C\) so that the resulting matrix
has \(j\)-th diagonal entry one. The preceding argument shows that
the same sequence can be applied to both matrices and that each step
preserves their sum and the rank congruence. The resulting matrices
therefore agree in their \(j\)-th rows. Hence the \(j\)-th row of
\(C+K\) is zero. Since \(j\) is arbitrary, \(C=K\).
\end{proof}

\begin{theorem}\label{thm:rigidity}
Let \(D\) be a connected non-even binary delta-matroid on \(E\), and
let \(N\) be any binary delta-matroid on the same labelled ground set.
If there exists \(c\in\FF\) such that
\begin{equation}\label{eq:rigidity-hyp}
 d_N(A)\equiv d_D(A)+c\pmod2
 \qquad\text{for every }A\subseteq E,
\end{equation}
then \(c=0\) and \(N=D\).
\end{theorem}
\begin{proof}
By binary representability, write \(D=D(C)^{\ast\mid S}\)
for some symmetric binary matrix \(C\) and \(S\subseteq E\).
Twisting both \(D\) and \(N\) by \(S\)
preserves~\eqref{eq:rigidity-hyp}. We may therefore assume
that \(D=D(C)\).
Twisting preserves connectedness and evenness. Hence \(H(C)\) is
connected by Lemma~\ref{lem:components}, and \(\diag C\ne\zero\).

Set \(C_0=C\) and \(N_0=N\). For a sequence of principal pivot
transforms at \(t_1,\ldots,t_k\), define
\[
 C_i=C_{i-1}\ast t_i,\qquad N_i=N_{i-1}^{\ast\mid t_i}
 \qquad(1\le i\le k),
\]
where \((C_{i-1})_{t_i t_i}=1\) at each step.
Put \(D_i=D(C_i)\) for \(0\le i\le k\), so each \(D_i\) is normal.
We claim that
\begin{equation}\label{eq:rigidity-induction}
\begin{gathered}
d_{N_k}(A)\equiv d_{D_k}(A)+c\pmod2
\quad\text{for all }A\subseteq E,\\
\F_{\min}(N_k)=\F_{\min}(N),\\
\varnothing\in\F(D_k).
\end{gathered}
\end{equation}
The case \(k=0\) follows from~\eqref{eq:rigidity-hyp} and the definitions.
Suppose that~\eqref{eq:rigidity-induction} holds for \(k\) and extend
the sequence by a pivot at \(t=t_{k+1}\) with \((C_k)_{tt}=1\).
Then \(\varnothing\) and \(\{t\}\) are feasible in \(D_k\), so \(d_{D_k}(\varnothing)=d_{D_k}(\{t\})=0\).
By~\eqref{eq:rigidity-induction}, \(d_{N_k}(\varnothing)=r_{\min}(N_k)\) and \(d_{N_k}(\{t\})=r_{\min}(N_k^{\ast\mid t})\) have the same parity. For each feasible \(F\) of \(N_k\), the sizes of \(F\) and \(F\triangle\{t\}\) differ by one, so the two minima differ by at most one. They must therefore coincide. Lemma~\ref{lem:min} gives \(\F_{\min}(N_{k+1})=\F_{\min}(N_k)\),
and no member of this family contains \(t\). Since
\(D_{k+1}=D_k^{\ast\mid t}\) and \(N_{k+1}=N_k^{\ast\mid t}\),
the distance congruence is preserved. This proves~\eqref{eq:rigidity-induction}
for \(k+1\).

Fix \(j\in E\). By Lemma~\ref{lem:propagation}, we may choose a sequence
of principal pivot transforms such that \((C_k)_{jj}=1\).
Applying the induction step with \(t=j\), we conclude that
no member of \(\F_{\min}(N_k)\) contains \(j\). By~\eqref{eq:rigidity-induction},
\(\F_{\min}(N_k)=\F_{\min}(N)\). Since \(j\) is arbitrary, \(\F_{\min}(N)=\{\varnothing\}\).
In particular, \(N\) is normal.

Evaluating~\eqref{eq:rigidity-hyp} at \(A=\varnothing\) gives \(c=0\). We may write \(N=D(K)\) for a symmetric binary matrix \(K\) by the proof of Lemma~\ref{lem:row-space} with \(A=\varnothing\). Equation~\eqref{eq:nullity} and the equality \(d_N(A)\equiv d_D(A)\pmod2\) imply \(\nul K[A]\equiv\nul C[A]\pmod2\).
Since both principal submatrices have order \(|A|\), their ranks have the same parity. Lemma~\ref{lem:matrix} now gives \(C=K\), and hence \(N=D\). Undoing the initial common twist completes the proof.
\end{proof}

\begin{remark}\label{rem:rigidity}

The assumptions that \(D\) is connected and non-even are both necessary in
Theorem~\ref{thm:rigidity}. Let \(X=\{x,y\}\) and put
\[
 Q_0=D\left(\begin{pmatrix}0&0\\0&0\end{pmatrix}\right),
 \qquad
 Q_1=D\left(\begin{pmatrix}0&1\\1&0\end{pmatrix}\right),
\]
where both matrices are indexed by \(X\). Then \(Q_0\) and \(Q_1\)
are distinct normal even binary delta-matroids, and \(Q_1\) is connected.
By Lemma~\ref{lem:even}, \(d_{Q_0}(A)\equiv d_{Q_1}(A)\equiv |A|\pmod2\) for every \(A\subseteq X\).
Thus \(D=Q_1\) and \(N=Q_0\) show that the assumption that \(D\) is non-even cannot be omitted.

Now let \(M\) be a connected non-even binary delta-matroid on a
ground set disjoint from \(X\). Since distance is additive under
direct sums, \(D=M\oplus Q_1\) and \(N=M\oplus Q_0\)
satisfy~\eqref{eq:rigidity-hyp} with \(c=0\), although \(D\ne N\).
Here \(D\) is non-even and disconnected, so connectedness is also necessary.
\end{remark}

\section{Classification theorem for partial-twuality polynomials}\label{sec:main}

We first establish two lemmas for \(\ast\times\) and then use
global twist to obtain the classification for \(\times\ast\).

\begin{lemma}\label{lem:width}
Let \(D\) be a binary delta-matroid on \(E\), and put \(n=|E|\)
and \(M=D^{\ast\times}\). For every \(A\subseteq E\),
\begin{equation}\label{eq:triality-width}
 w(D^{\ast\times\mid A})=n-d_D(A)-d_M(A).
\end{equation}
\end{lemma}
\begin{proof}
Put \(N=D^{\ast\times\mid A}\). Since operations on distinct elements commute, \(N=(D^{\ast\mid A})^{\times\mid A}\) and \(M^{\ast\mid A}=(N^\ast)^{\times\mid (E\setminus A)}\).
Indeed, both sides of the second equality are obtained from \(D\) by
applying \(\ast\times\ast\) on \(A\) and \(\ast\times\) on \(E\setminus A\).
Since loop complementation preserves \(r_{\min}\)~\cite{BHGroup}, we have
\[
\begin{aligned}
 r_{\min}(N)&=r_{\min}(D^{\ast\mid A})=d_D(A),\\
 r_{\min}(N^\ast)&=r_{\min}(M^{\ast\mid A})=d_M(A).
\end{aligned}
\]
The result follows from
\[
 w(N)=n-r_{\min}(N)-r_{\min}(N^\ast).
\]
\end{proof}

\begin{lemma}\label{lem:fixed}
Let \(D\) be a binary delta-matroid on \(E\), and put \(n=|E|\). If \(D^{\ast\times}=D\), then \(n\) is even and \({}^{\partial}w_D^{\ast\times}\) is even.
\end{lemma}
\begin{proof}
Let \([U\mid V]\) represent \(D\), and let \(L\) be its row space.
By~\eqref{eq:actions}, \([V\mid U+V]\) represents \(D^{\ast\times}\).
Since \(D^{\ast\times}=D\), Lemma~\ref{lem:row-space} implies that these
matrices have the same row space. Thus the map
\((x,y)\mapsto(y,x+y)\) sends \(L\) to itself. For every \((x,y)\in L\),
successive applications give
\[
 (x,y)\longmapsto(y,x+y)\longmapsto(x+y,x)\longmapsto(x,y).
\]
The three vectors are distinct unless \((x,y)=(0,0)\).
Since \(\dim L=n\), the \(2^n-1\) nonzero vectors of \(L\)
are partitioned into triples. Thus \(3\mid 2^n-1\), so \(n\) is even.
By Lemma~\ref{lem:width},
\[
 w(D^{\ast\times\mid A})=n-2d_D(A)\qquad(A\subseteq E),
\]
so \({}^{\partial}w_D^{\ast\times}\) is even.
\end{proof}

\begin{theorem}\label{thm:main}
\StructuralClassification
\end{theorem}
\begin{proof}
We first consider \(\bullet=\ast\times\). Put \(M=D^{\ast\times}\).
By Lemma~\ref{lem:width}, the exponents of \({}^{\partial}w_D^{\ast\times}\)
have a single parity if and only if \(d_M(A)\equiv d_D(A)+c\pmod2\)
for some constant \(c\in\FF\) and all \(A\subseteq E\).

If \(D\) is even, then \(d_D(A)\equiv |A|+q\pmod2\) for some
\(q\in\FF\) by Lemma~\ref{lem:even}. Applying Lemma~\ref{lem:even} to \(M\),
we conclude that
\[
 d_M(A)\equiv d_D(A)+c\pmod2
\]
for some \(c\in\FF\) and every \(A\subseteq E\) if and only if \(M\) is even.
In this case, all exponents are even since \(w(D)\) is even and
occurs for \(A=\varnothing\).

If \(D\) is non-even and this congruence holds,
Theorem~\ref{thm:rigidity} gives \(M=D\). Conversely, if \(M=D\),
Lemma~\ref{lem:fixed} implies that \({}^{\partial}w_D^{\ast\times}\) is even.

For \(\bullet=\times\ast\), we use the fact that global twist conjugates
\(\ast\times\) to \(\times\ast\)~\cite[Theorem~11]{YJ}. For every \(A\subseteq E\), \((D^\ast)^{\ast\times\mid A}=(D^{\times\ast\mid A})^\ast\).
Since global twist preserves width, summing over \(A\) gives \({}^{\partial}w_D^{\times\ast}={}^{\partial}w_{D^\ast}^{\ast\times}\).
Global twist also preserves connectedness and evenness, so we may apply
the case \(\bullet=\ast\times\) to \(D^\ast\). Taking \(A=E\) above gives
\((D^\ast)^{\ast\times}=(D^{\times\ast})^\ast\).
Thus, if \(D\) is even, \((D^\ast)^{\ast\times}\) is even exactly when
\(D^{\times\ast}\) is even. If \(D\) is non-even, then
\((D^\ast)^{\ast\times}=D^\ast\) exactly when \(D^{\times\ast}=D\).

In either case, if the polynomial is not even, both parities occur.
Theorem~\ref{thm:known} then gives the required interpolation.
\end{proof}

\begin{corollary}\label{cor:components}
Let \(D_1,\ldots,D_s\) be the connected components of a binary
delta-matroid \(D\). For each \(\bullet\in\{\ast\times,\times\ast\}\),
the polynomial \({}^{\partial}w_D^\bullet\) is even if and only if
\({}^{\partial}w_{D_i}^\bullet\) is even for every \(i\).
Otherwise, the polynomial is both even-interpolating and odd-interpolating.
\end{corollary}
\begin{proof}
By~\eqref{eq:product}, if every factor is even, then so is the product.
Otherwise, some factor has exponents of both parities by
Theorem~\ref{thm:main}. Since all factors are nonzero and have
nonnegative coefficients, the product also has exponents of both
parities. The result now follows from Theorem~\ref{thm:known}.
\end{proof}

\section{Matrix criteria for partial-twuality polynomials}\label{sec:cases}

\subsection{Examples for \texorpdfstring{\(\ast\times\) and \(\times\ast\)}{the two operations of order three}}\label{sec:triality}

\begin{example}\label{ex:triality-two-element-fixed-point}
Let \(D=D(C)\), where
\[
C=\begin{pmatrix}0&1\\1&1\end{pmatrix}.
\]
The graph \(H(C)\) is connected, \(\diag C\ne\zero\), and \(\mathcal F(D)=\{\varnothing,\{2\},\{1,2\}\}\).
A direct calculation gives \(C^2+C+I=0\). Hence \(C\) is nonsingular and \([C\mid I+C]=C[I\mid C]\).
Since \([C\mid I+C]\) represents \(D^{\ast\times}\), we have \(D^{\ast\times}=D\).

By Lemma~\ref{lem:width}, \(w(D^{\ast\times\mid A})=2-2d_D(A)\).
For \(A=\varnothing,\{1\},\{2\},\{1,2\}\), the distances \(d_D(A)\) are \(0,1,0,0\), respectively.
Moreover, since \(D^{\ast\times}=D\), for every \(A\subseteq E\),
\[
D^{\times\ast\mid A}
=(D^{\ast\times})^{\times\ast\mid A}
=D^{\ast\times\mid E\setminus A}.
\]
Hence, by complementation,
\[
{}^{\partial}w_D^{\ast\times}(z)
={}^{\partial}w_D^{\times\ast}(z)
=1+3z^2.
\]
\end{example}

\begin{example}\label{ex:triality-triangle}
Let
\[
C=\begin{pmatrix}
0&1&1\\
1&0&1\\
1&1&0
\end{pmatrix}.
\]
The graph \(H(C)\) is a triangle and hence is connected. The matrix
\(C\) is alternating. The feasible sets of \(D(C)\) are \(\varnothing\) and the three two-element subsets.
Moreover, \(C\one=\zero\).
By symmetry, the widths depend only on \(|A|\). For \(|A|=0,1,2,3\), respectively, Proposition~\ref{prop:matrix-width} gives widths \(2,2,2,0\) for \(\ast\times\) and \(2,3,1,1\) for \(\times\ast\). Weighting by \(\binom{3}{|A|}\) gives
\[
{}^{\partial}w_{D(C)}^{\ast\times}(z)=1+7z^2,
\qquad
{}^{\partial}w_{D(C)}^{\times\ast}(z)=4z+z^2+3z^3.
\]
Thus \({}^{\partial}w_{D(C)}^{\ast\times}\) is even, whereas
\({}^{\partial}w_{D(C)}^{\times\ast}\) has exponents of both parities.
\end{example}

\subsection{Loop complementation and its dual}\label{sec:loop}

\begin{proposition}\label{prop:loop}
Let \(D\) be a binary delta-matroid on \(E\). The polynomial \({}^{\partial}w_D^\times\) has a
single parity if and only if \(\F(D)=\{E\}\).
In this case, \({}^{\partial}w_D^\times(z)=2^{|E|}\). Likewise, \({}^{\partial}w_D^{\ast\times\ast}\)
has a single parity if and only if \(\F(D)=\{\varnothing\}\), in which
case \({}^{\partial}w_D^{\ast\times\ast}(z)=2^{|E|}\).
\end{proposition}
\begin{proof}
Since every binary delta-matroid is vf-safe, both polynomials are
interpolating by Yan and Jin~\cite[Proposition~17]{YJ}.
An interpolating polynomial with a single parity is a monomial.
The stated conditions therefore follow from~\cite[Theorem~24]{YJ}.

If \(\F(D)=\{E\}\), every partial loop complementation leaves \(D\)
unchanged. Hence \({}^{\partial}w_D^\times(z)=2^{|E|}\).
The corresponding formula for \(\ast\times\ast\) follows by
duality~\cite[Theorem~11]{YJ}.
\end{proof}

\subsection{Matrix criteria and an algorithm}\label{sec:tests}

Li, Jin, and Yan~\cite{LJYFano} characterized the evenness
of binary delta-matroids under global vertex flips in terms
of circuit parities. We now give matrix criteria for the evenness
of \({}^{\partial}w_D^{\ast\times}\) and \({}^{\partial}w_D^{\times\ast}\).

\begin{theorem}\label{thm:tests}
Let \(D=D(C)^{\ast\mid S}\) be a connected binary delta-matroid
on \(E\), and put \(n=|E|\). Let \([U\mid V]\) be obtained from
\([I_n\mid C]\) by swapping the two columns in each pair indexed by \(S\).
\begin{enumerate}
\item If \(C\) is alternating, then
\[
\begin{aligned}
 {}^{\partial}w_D^{\ast\times}\text{ is even}
 &\quad\Longleftrightarrow\quad V\one=\zero,\\
 {}^{\partial}w_D^{\times\ast}\text{ is even}
 &\quad\Longleftrightarrow\quad U\one=\zero.
\end{aligned}
\]
\item If \(C\) is non-alternating, then for each
\(\bullet\in\{\ast\times,\times\ast\}\), the polynomial
\({}^{\partial}w_D^\bullet\) is even if and only if
\begin{equation}\label{eq:stack}
 \rk\begin{pmatrix}
 U&V\\
 V&U+V
 \end{pmatrix}=n.
\end{equation}
\end{enumerate}
In either case, if the polynomial is not even, it is both even-interpolating and odd-interpolating. The criteria are independent of the
chosen representation.
\end{theorem}

\begin{proof}
For any representation \([U\mid V]\) of \(D\) as in Section~\ref{subsec:paired}, we first show that
\begin{equation}\label{eq:even-pair}
 D\text{ is even}
 \quad\Longleftrightarrow\quad
 \diag(UV^{\mathsf T})=\zero.
\end{equation}
Let \(L\) be the row space of \([U\mid V]\), and put \(q(x,y)=x\cdot y\) for \(x,y\in\FF^n\).
For any \((x,y),(x',y')\in L\), \eqref{eq:uv-identity} gives \(x\cdot y'+x'\cdot y=0\).
Hence \(q(x+x',y+y')=q(x,y)+q(x',y')\).
Thus \(q\) vanishes on \(L\) if and only if it vanishes on every
row of \([U\mid V]\), or equivalently, if and only if \(\diag(UV^{\mathsf T})=\zero\).

Choose \(A\in\F(D)\). Swap the column pairs indexed by \(A\) and
multiply on the left by \(T_A^{-1}\), as in the proof of Lemma~\ref{lem:row-space}.
The swaps preserve \(q\), and the row operation preserves the row
space. Thus \(q\) vanishes on \(L\) if and only if it vanishes on
the rows of the resulting matrix \([I\mid K]\), or equivalently,
if and only if \(\diag K=\zero\). Since the swaps correspond to a
twist, which preserves evenness, Section~\ref{subsec:binary} gives
\eqref{eq:even-pair}.

Suppose \(C\) is alternating. Then \(D\) is even, so
\(\diag(UV^{\mathsf T})=\zero\). By~\eqref{eq:actions},
\(D^{\ast\times}\) and \(D^{\times\ast}\) are represented by
\([V\mid U+V]\) and \([U+V\mid U]\), respectively.
Over \(\FF\), each entry equals its square, so the diagonal
of \(VV^{\mathsf T}\) consists of the row sums of \(V\), and
likewise for \(U\). Hence
\[
\begin{aligned}
 \diag\bigl(V(U+V)^{\mathsf T}\bigr)
 &=\diag(UV^{\mathsf T})+V\one=V\one,\\
 \diag\bigl((U+V)U^{\mathsf T}\bigr)
 &=U\one+\diag(UV^{\mathsf T})=U\one.
\end{aligned}
\]
Now~\eqref{eq:even-pair} and Theorem~\ref{thm:main}(1) give~(1).

Suppose \(C\) is non-alternating. Then \(D\) is non-even.
Since \(D^{\ast\times}=D\) if and only if \(D^{\times\ast}=D\),
Theorem~\ref{thm:main}(2) reduces both tests to \(D^{\ast\times}=D\).
By Lemma~\ref{lem:row-space} and the invariance of feasibility under
invertible row operations, \(D^{\ast\times}=D\) if and only if the matrices
\[
 [U\mid V]\qquad\text{and}\qquad[V\mid U+V]
\]
have the same row space. Since both matrices have row rank \(n\),
this is equivalent to~\eqref{eq:stack}. This proves~(2).

Theorem~\ref{thm:main} gives the interpolation assertion.
Each test is equivalent to a condition on \(D\) itself, so its
outcome is independent of the representation.
\end{proof}

For an arbitrary binary delta-matroid \(D=D(C)^{\ast\mid S}\), let
\(E_1,\ldots,E_s\) be the vertex sets of the connected components of
\(H(C)\). By Lemma~\ref{lem:components}, the components of \(D\) are
\[
 D_i=D(C_i)^{\ast\mid(S\cap E_i)},\qquad C_i=C[E_i].
\]
Ordering rows and columns by component makes \(C,U,V\) block diagonal.
Each \(D_i\) is represented by \([U_i\mid V_i]\), where
\[
 U_i=U[E_i,E_i],\qquad V_i=V[E_i,E_i].
\]
For each \(i\), we apply Theorem~\ref{thm:tests} with \(n=|E_i|\).
By Corollary~\ref{cor:components}, the polynomial for either operation
is even exactly when every component passes the corresponding test.

Next, we give an algorithm that takes the feasible sets of a binary
delta-matroid \(D\) as input and classifies \({}^{\partial}w_D^\bullet\)
for each \(\bullet\in\{\times,\ast\times\ast,\ast\times,\times\ast\}\).

\begin{breakablealgorithm}

\captionsetup[algorithm]{
    hypcap=false,
    aboveskip=3pt,
    font=small,
    justification=raggedright,
    singlelinecheck=false,
    margin=0pt
}

\noindent
\captionof{algorithm}{Classification of the four partial-twuality polynomials}
\label{alg:four-partial-twuality}

\vspace{-0.5\baselineskip}
\noindent\rule{\linewidth}{0.4pt}

\begingroup
\linespread{1}\fontsize{10}{12}\selectfont
\setlength{\itemsep}{0pt}
\setlength{\parsep}{0pt}
\setlength{\topsep}{1pt}
\setlength{\partopsep}{0pt}

\begin{algorithmic}[1]

\Require A binary delta-matroid \(D=(E,\F)\) with \(E=\{e_1,\ldots,e_n\}\)
and \(\F\) given as a list of characteristic vectors.
\Ensure A symmetric binary matrix \(C\) and \(S\in\F\) with
\(D=D(C)^{\ast\mid S}\), and the four types
\(T^\times,T^{\ast\times\ast},T^{\ast\times},T^{\times\ast}\).
Here \(\mathrm{Even}\) denotes an even polynomial and \(\mathrm{Both}\)
a polynomial that is both even-interpolating and odd-interpolating.
\Statex \textit{All matrix and vector operations are over \(\FF\).}

\State Choose \(S\in\F\).
\For{\(i=1,\ldots,n\)}
    \State \(c_{ii}\gets\mathbf1_{\{S\triangle\{e_i\}\in\F\}}\)
\EndFor
\For{\(1\le i<j\le n\)}
    \State \(c_{ij}\gets c_{ji}\gets
        \mathbf1_{\{S\triangle\{e_i,e_j\}\in\F\}}+c_{ii}c_{jj}\)
\EndFor
\State \(C\gets(c_{ij})_{n\times n}\)
\State Obtain \([U\mid V]\) from \([I_n\mid C]\) by swapping the column pairs indexed by \(S\).
\State Find the vertex sets \(E_1,\ldots,E_s\) of the connected components of \(H(C)\).
\State \(T^{\ast\times}\gets\mathrm{Even},\quad T^{\times\ast}\gets\mathrm{Even}\)
\For{\(i=1,\ldots,s\)}
    \State \(C_i\gets C[E_i],\quad U_i\gets U[E_i,E_i],\quad V_i\gets V[E_i,E_i]\)
    \If{\(\diag C_i=\zero\)}
        \State \textbf{if} \(V_i\one\ne\zero\) \textbf{then} \(T^{\ast\times}\gets\mathrm{Both}\)
        \State \textbf{if} \(U_i\one\ne\zero\) \textbf{then} \(T^{\times\ast}\gets\mathrm{Both}\)
    \Else
        \If{\(\displaystyle\rk_{\mathbb F_2}\begin{pmatrix}U_i&V_i\\ V_i&U_i+V_i\end{pmatrix}\ne |E_i|\)}
            \State \(T^{\ast\times}\gets\mathrm{Both},\quad T^{\times\ast}\gets\mathrm{Both}\)
        \EndIf
    \EndIf
\EndFor
\State \(T^\times\gets\mathrm{Even}\) if \(\F=\{E\}\), and \(\mathrm{Both}\) otherwise.
\State \(T^{\ast\times\ast}\gets\mathrm{Even}\) if \(\F=\{\varnothing\}\), and \(\mathrm{Both}\) otherwise.
\State \Return \((C,S,T^\times,T^{\ast\times\ast},T^{\ast\times},T^{\times\ast})\).

\end{algorithmic}

\endgroup

\end{breakablealgorithm}
\par\medskip

\noindent\textit{Correctness of Algorithm~\ref{alg:four-partial-twuality}.}
Following Deng and Lin~\cite{DL}, we recover \(C\) from \(\F\).
By~\eqref{eq:recovery} and the proof of
Lemma~\ref{lem:row-space}, \(D^{\ast\mid S}=D(C)\).
Hence \([U\mid V]\) represents \(D\) by
Lemma~\ref{lem:distance-rank}.
The classifications for \(\ast\times\) and \(\times\ast\) follow from
Theorem~\ref{thm:tests} and Corollary~\ref{cor:components},
and those for \(\times\) and \(\ast\times\ast\) from
Proposition~\ref{prop:loop} and Theorem~\ref{thm:known}.
Thus the classifications are independent of the choice of \(S\).

\subsection{Classification for symmetric binary matrices}\label{sec:normal}

\begin{corollary}\label{cor:normal}
Let \(D(C)\) be a connected normal binary delta-matroid on a nonempty ground set.
\begin{enumerate}
\item If \(C\) is alternating, then \({}^{\partial}w_{D(C)}^{\ast\times}\) is even if and only if \(C\one=\zero\), whereas \({}^{\partial}w_{D(C)}^{\times\ast}\) has exponents of both parities.
\item If \(C\) is non-alternating, each of the polynomials \({}^{\partial}w_{D(C)}^{\ast\times}\) and \({}^{\partial}w_{D(C)}^{\times\ast}\) is even if and only if \(C^2+C+I=0\).
\end{enumerate}
For any nonsingular symmetric binary matrix \(C\), the equivalence
in~(2) holds for both polynomials, whether or not \(H(C)\) is connected.
\end{corollary}
\begin{proof}
For \(D(C)\) we have \(U=I\) and \(V=C\). If \(C\) is alternating,
Theorem~\ref{thm:tests}(1) gives \(C\one=\zero\) as the condition
for \({}^{\partial}w_{D(C)}^{\ast\times}\) to be even. For \(\times\ast\)
the condition is \(\one=\zero\), which is impossible on a nonempty
ground set. Thus both parities occur for \(\times\ast\).

If \(C\) is non-alternating, the test~\eqref{eq:stack} is equivalent to equality of the row spaces of \([I\mid C]\) and \([C\mid I+C]\). If these row spaces are equal, there is an invertible matrix \(R\) such that
\(R[I\mid C]=[C\mid I+C]\).
Comparing the two blocks gives
\[
 R=C,\qquad RC=I+C.
\]
Hence \(C^2+C+I=0\).
Conversely, if \(C^2+C+I=0\), then \(C(C+I)=I\).
Thus \(C\) is invertible and
\([C\mid I+C]=C[I\mid C]\),
so the two matrices have the same row space. The same condition applies to \(\times\ast\), because a system is fixed by \(\ast\times\) if and only if it is fixed by \(\times\ast\). This proves the corresponding criterion for the inverse operation.

Finally, let \(C\) be nonsingular and let \(C_i\) be the principal
blocks corresponding to the connected components of \(H(C)\).
Each \(C_i\) is nonsingular. If \(C_i\) is alternating, then
\(C_i\one\ne\zero\), so neither polynomial for \(D(C_i)\) is even
by~(1). Thus, if either polynomial for \(D(C)\) is even,
Corollary~\ref{cor:components} and~(2) imply that every block
satisfies \(C_i^2+C_i+I=0\). Hence \(C^2+C+I=0\).

Conversely, if \(C^2+C+I=0\), then \(C_i^{-1}=C_i+I\) for every
block. If \(C_i\) were alternating, its inverse would also be
alternating, since for \(x=C_i y\) we have
\(x^{\mathsf T}C_i^{-1}x=y^{\mathsf T}C_i y=0\).
But \(C_i+I\) would have all diagonal entries equal to one.
Thus every block is non-alternating, and~(2) together with
Corollary~\ref{cor:components} gives the result.
\end{proof}

\begin{example}\label{ex:six}
Let \(E=\{1,\ldots,6\}\) and let \(C\) be the symmetric binary matrix
\[
C=\begin{pmatrix}
0&0&0&1&1&1\\
0&0&1&0&1&1\\
0&1&1&1&0&1\\
1&0&1&1&0&1\\
1&1&0&0&1&1\\
1&1&1&1&1&0
\end{pmatrix}.
\]
Put \(D=D(C)^{\ast\mid\{1,2\}}\). Since \(H(C)\) is connected and
\(\diag C\ne\zero\), \(D\) is connected and non-even.
Let \([U\mid V]\) be the matrix in Theorem~\ref{thm:tests}.
Direct computation gives
\[
\rk U=\rk V=4,
\qquad
\rk\begin{pmatrix}U&V\\V&U+V\end{pmatrix}=6.
\]
Equation~\eqref{eq:ranks} therefore yields
\[
r_{\min}(D)=6-\rk U=2,
\qquad
r_{\max}(D)=\rk V=4.
\]
In particular, neither \(\varnothing\) nor \(E\) is feasible.

By Theorem~\ref{thm:tests}(2), both \({}^{\partial}w_D^{\ast\times}\) and
\({}^{\partial}w_D^{\times\ast}\) are even. Hence \(D^{\ast\times}=D\) by
Theorem~\ref{thm:main}(2).

Since \(\varnothing,E\notin\F(D)\), Proposition~\ref{prop:loop}
implies that both \({}^{\partial}w_D^\times\) and
\({}^{\partial}w_D^{\ast\times\ast}\)
have exponents of both parities.

\begingroup\emergencystretch=5em To compute \({}^{\partial}w_D^{\ast\times}\) and \({}^{\partial}w_D^{\times\ast}\), we first use Lemma~\ref{lem:width} and
\(D^{\ast\times}=D\) to obtain \mbox{\(w(D^{\ast\times\mid A})=6-2d_D(A)\)}.
By~\eqref{eq:nullity}, \(d_D(A)=d_{D(C)}(A\triangle\{1,2\})=\nul C[A\triangle\{1,2\}]\).
Enumerating the \(64\) principal submatrices of \(C\) gives the following table.\par\endgroup
\[
\begin{array}{c|r|c|r}
d&\#\{A\subseteq E:d_D(A)=d\}&w(D^{\ast\times\mid A})&\text{coefficient}\\
\hline
0&40&6&40\\
1&22&4&22\\
2&2&2&2
\end{array}
\]
Hence, by the same argument as in
Example~\ref{ex:triality-two-element-fixed-point},
\[
{}^{\partial}w_D^{\ast\times}(z)
={}^{\partial}w_D^{\times\ast}(z)
=2z^2+22z^4+40z^6.
\]
\end{example}

We now return to Problem~1. Let \(C\)
be a symmetric binary matrix indexed by \(E\). For \(\bullet=\ast\), Deng
and Lin~\cite[Corollary~3.4]{DL} showed that
\(P_{\langle\ast\rangle}(C,z)\) has a single parity if and only if
\(C_i^2=I\) for every non-alternating principal block \(C_i\) corresponding
to a connected component of \(H(C)\). The common parity is \(\rk C\bmod 2\),
as seen by taking \(A=\varnothing\).

By Propositions~\ref{prop:matrix-width} and~\ref{prop:loop},
\(P_{\langle\times\rangle}(C,z)\) has a single parity if and only if
\(\F(D(C))=\{E\}\), which is equivalent to \(E=\varnothing\) since
\(\varnothing\) is feasible. Similarly,
\(P_{\langle\ast\times\ast\rangle}(C,z)\) has a single parity if and
only if \(\F(D(C))=\{\varnothing\}\), or equivalently \(C=0\).
Indeed, a nonzero diagonal entry gives a feasible singleton, and if
the diagonal is zero, a nonzero off-diagonal entry gives a feasible pair.
In each of these two cases the polynomial is constant when the condition holds.

For all five operations, if the exponents have a single parity, the
polynomial is interpolating in that parity by~\cite[Theorem~27]{DJY}.
If both parities occur, the polynomial is both even-interpolating and
odd-interpolating by Proposition~\ref{prop:matrix-width} and
Theorem~\ref{thm:known}.

\begin{corollary}\label{cor:problem38}
\MatrixClassification
\end{corollary}
\begin{proof}
Let \(D=D(C)\). By Proposition~\ref{prop:matrix-width}, \(P_{\langle\ast\times\rangle}(C,z)={}^{\partial}w_D^{\ast\times}(z)\) and \(P_{\langle\times\ast\rangle}(C,z)={}^{\partial}w_D^{\times\ast}(z)\).
By Lemma~\ref{lem:components}, the connected components of \(D\) are
\(D(C_1),\ldots,D(C_s)\). Thus (1) follows from
Corollaries~\ref{cor:components} and~\ref{cor:normal}.

For (2), suppose that \(P_{\langle\times\ast\rangle}(C,z)\) is even.
By Corollary~\ref{cor:components}, the partial-\(\times\ast\) polynomial
of each \(D(C_i)\) is even. Corollary~\ref{cor:normal}(1) rules out
alternating blocks, and part~(2) of the same corollary gives
\(C_i^2+C_i+I=0\) for every \(i\). Hence \(C^2+C+I=0\).
Conversely, if \(C^2+C+I=0\), then \(C(C+I)=I\), so \(C\) is nonsingular.
The last assertion of Corollary~\ref{cor:normal} now gives the converse.

The interpolation assertion in both cases follows from
Corollary~\ref{cor:components}.
\end{proof}

\section{Application to ribbon graphs}
\label{sec:ribbon}

We apply our classification to ribbon graphs via their associated delta-matroids.

\subsection{Ribbon graphs}\label{subsec:ribbon-graphs}

Taking a small neighbourhood of each vertex and edge of a cellularly
embedded graph gives a ribbon graph.

\begin{definition}[{\cite{BR2002}}]\label{def:ribbon}
A \emph{ribbon graph} \(G=(V(G),E(G))\) is a surface with boundary
formed from two finite sets of closed topological discs, a set \(V(G)\)
of \emph{vertices} and a set \(E(G)\) of \emph{edges}. Discs of the
same type are pairwise disjoint, and the following conditions hold.
\begin{enumerate}
\item[(a)] The vertices meet the edges in pairwise disjoint line segments.
\item[(b)] Each such segment lies on the boundary of exactly one vertex
and on the boundary of exactly one edge.
\item[(c)] Each edge contains exactly two such segments.
\end{enumerate}
\end{definition}

A \emph{ribbon subgraph} of \(G\) is obtained by deleting vertices
and edges, with all incident edges deleted whenever a vertex is deleted.
A \emph{spanning ribbon subgraph} is obtained by deleting edges only.
For \(A\subseteq E(G)\), we denote by \((V(G),A)\) the spanning ribbon
subgraph with edge set \(A\).

A \emph{quasi-tree} is a connected ribbon graph with exactly one boundary
component. If \(G\) is connected, a \emph{spanning quasi-tree} of \(G\)
is a spanning ribbon subgraph with exactly one boundary component.
If \(G\) is disconnected, a spanning quasi-tree of \(G\) is the disjoint
union of a spanning quasi-tree of each connected component of \(G\).

Write \(v(G),e(G),f(G)\) and \(k(G)\) for the numbers of vertices,
edges, boundary components and connected components of \(G\), respectively.
The \emph{Euler genus} of \(G\) is
\[
 \varepsilon(G)=2k(G)-v(G)+e(G)-f(G).
\]

\subsection{Partial duality, partial Petriality and partial-twualities}
\label{subsec:ribbon-operations}

Let \(G\) be a ribbon graph and \(A\subseteq E(G)\).

\begin{definition}[{\cite{Chmutov2009}}]\label{def:ribbon-dual}
The \emph{partial dual} \(G^{\delta\mid A}\) is obtained by gluing a disc
along each boundary component of \((V(G),A)\) and removing the interiors
of the original vertex-discs. The new discs form the vertex set of
\(G^{\delta\mid A}\), and the edge-discs retain their labels.
\end{definition}

In particular, \(v(G^{\delta\mid A})=f((V(G),A))\), and
\(G^{\delta\mid E(G)}\) is the geometric dual of \(G\).

\begin{definition}[{\cite{EM2012,GMT2021}}]\label{def:ribbon-petrial}
The \emph{partial Petrial} \(G^{\tau\mid A}\) is obtained from \(G\)
by giving each edge in \(A\) a half-twist. The \emph{Petrial} of \(G\)
is \(G^{\tau\mid E(G)}\).
\end{definition}

\Needspace{6\baselineskip}
Let
\[
 \mathcal R=\langle\delta,\tau\mid\delta^2,\tau^2,(\delta\tau)^3\rangle
\]
be the \emph{ribbon group} generated by partial duality \(\delta\)
and partial Petriality \(\tau\)~\cite{EM2012}.
For \(g\in\mathcal R\), write \(G^{g\mid A}\) for the result of applying
\(g\) to each edge in \(A\), and put \(G^g=G^{g\mid E(G)}\).
As for set systems, we read products from left to right, so that
\(G^{\delta\tau\mid A}=(G^{\delta\mid A})^{\tau\mid A}\).

Let \(\mathcal B\) be the group generated by twist and loop complementation
on a single element. The isomorphism \(\eta:\mathcal R\to\mathcal B\)
given by \(\eta(\delta)=\ast\) and \(\eta(\tau)=\times\) identifies
the five nonidentity operations as follows.
\[
\begin{array}{c|ccccc}
g & \delta & \tau & \delta\tau & \tau\delta & \delta\tau\delta\\
\hline
\eta(g) & \ast & \times & \ast\times & \times\ast & \ast\times\ast
\end{array}
\]

\subsection{Ribbon-graphic delta-matroids and partial-twuality polynomials}
\label{subsec:ribbon-dm}

For a ribbon graph \(G\), let
\[
 \F(G)=\{F\subseteq E(G):(V(G),F)\text{ is a spanning quasi-tree of }G\}.
\]
The set system \(D(G)=(E(G),\F(G))\) is a binary delta-matroid~\cite{CMNR}.
A delta-matroid is \emph{ribbon-graphic} if it is isomorphic to \(D(G)\)
for some ribbon graph \(G\).

For every \(g\in\mathcal R\) and \(A\subseteq E(G)\),
we have~\cite{CMNR,CMNR2019}
\begin{equation}\label{eq:ribbon-width}
 D(G^{g\mid A})=D(G)^{\eta(g)\mid A},
 \qquad
 \varepsilon(G^{g\mid A})=w(D(G)^{\eta(g)\mid A}).
\end{equation}

\begin{definition}[{\cite{GMT2020,GMT2021}}]\label{def:ribbon-poly}
For \(g\in\{\delta,\tau,\delta\tau,\tau\delta,\delta\tau\delta\}\), the \emph{partial-\(g\) polynomial}
of a ribbon graph \(G\) is
\[
 {}^{\partial}\varepsilon_G^g(z)
 =\sum_{A\subseteq E(G)}z^{\varepsilon(G^{g\mid A})}.
\]
\end{definition}

\begin{proposition}[{\cite{YJ}}]\label{prop:ribbon-poly}
For every ribbon graph \(G\) and every \(g\in\{\delta,\tau,\delta\tau,\tau\delta,\delta\tau\delta\}\),
\[
 {}^{\partial}\varepsilon_G^g(z)={}^{\partial}w_{D(G)}^{\eta(g)}(z).
\]
\end{proposition}

\subsection{Classification of partial-twuality polynomials of ribbon graphs}
\label{subsec:ribbon-class}

For the two operations of order three, we determine which of the three
cases in~\cite[Corollary~23]{LYJ} occurs.

\begin{corollary}\label{cor:ribbon}
Let \(D_1,\ldots,D_s\) be the connected components of \(D(G)\) for a
ribbon graph \(G\), and let \(g\in\{\delta\tau,\tau\delta\}\).
Then \({}^{\partial}\varepsilon_G^g(z)\) is even if and only if
the following conditions hold for every \(i\).
\begin{enumerate}
\item If \(D_i\) is even, then \(D_i^{\eta(g)}\) is even.
\item If \(D_i\) is non-even, then \(D_i^{\eta(g)}=D_i\) as labelled delta-matroids.
\end{enumerate}
Otherwise, the polynomial is both even-interpolating and odd-interpolating.
\end{corollary}
\begin{proof}
Since \(D(G)\) is binary, Corollary~\ref{cor:components} applies to
\({}^{\partial}w_{D(G)}^{\eta(g)}\) for both choices of \(g\).
The result follows from Theorem~\ref{thm:main} applied to each \(D_i\)
and Proposition~\ref{prop:ribbon-poly}.
\end{proof}

\begin{corollary}\label{cor:ribbon-loop}
Let \(G\) be a ribbon graph with \(v(G)\) vertices and \(k(G)\) connected components.
\begin{enumerate}
\item \({}^{\partial}\varepsilon_G^\tau(z)\) has a single parity if and
only if the underlying graph of \(G\) is a forest.
In this case, \({}^{\partial}\varepsilon_G^\tau(z)=2^{|E(G)|}\).
\item \({}^{\partial}\varepsilon_G^{\delta\tau\delta}(z)\) has a single
parity if and only if \(v(G)=k(G)\) and \(\varepsilon(G)=0\).
In this case, \({}^{\partial}\varepsilon_G^{\delta\tau\delta}(z)=2^{|E(G)|}\).
\end{enumerate}
In each case, if the stated condition fails, the polynomial is both
even-interpolating and odd-interpolating.
\end{corollary}
\begin{proof}
By Propositions~\ref{prop:ribbon-poly} and~\ref{prop:loop}, it suffices
to characterize the cases \(\F(D(G))=\{E(G)\}\) and
\(\F(D(G))=\{\varnothing\}\), respectively.

For (1), choose a spanning tree in each connected component of \(G\).
The union of their edge sets is a feasible set of \(D(G)\).
Thus \(\F(D(G))=\{E(G)\}\) forces the underlying graph of \(G\) to be
a forest. Conversely, if the underlying graph is a forest, then
\(E(G)\) is the unique feasible set of \(D(G)\).

For (2), \(\F(D(G))=\{\varnothing\}\) if and only if both
\(r_{\min}(D(G))\) and \(w(D(G))\) are zero. These quantities are
\(v(G)-k(G)\) and \(\varepsilon(G)\), respectively,
by~\cite[Proposition~5.3(2)--(3)]{CMNR}.
The remaining cases follow from~\cite[Corollary~23]{LYJ}.
\end{proof}

\section*{Acknowledgements}
This work was supported by the National Natural Science Foundation of China (grant no. 12471326).

\end{document}